\documentclass[11pt]{amsart}

\usepackage[T1]{fontenc}
\usepackage{lmodern,amsmath,amssymb,amsthm,array,microtype}
\usepackage[dvipsnames]{xcolor}
\usepackage{tikz}
\usetikzlibrary{arrows.meta}
\tikzset{
  graph vertex/.style={circle,draw=black!75,fill=white,line width=.45pt,
    inner sep=0pt,minimum size=5.6mm,font=\small},
  red column/.style={-{Stealth[length=2mm,width=1.45mm]},BrickRed,line width=.85pt},
  blue column/.style={-{Stealth[length=2mm,width=1.45mm]},RoyalBlue,line width=.85pt},
}
\PassOptionsToPackage{hyphens}{url}
\usepackage{hyperref}
\definecolor{darkblue}{rgb}{0,0,0.7}
\hypersetup{colorlinks=true,citecolor=darkblue,linkcolor=darkblue,urlcolor=darkblue,
 pdftitle={The Saxl Conjecture},
 pdfauthor={Zachary Slonim},pdfsubject={An exposition of OpenAI's proof of the Saxl conjecture}}
\newcommand{\defn}[1]{\emph{\textcolor{darkblue}{#1}}}
\makeatletter
\def\th@plain{\thm@notefont{}\itshape}
\def\th@definition{\thm@notefont{}\normalfont}
\makeatother
\newtheorem{thm}{Theorem}[section]

\newtheorem{lem}[thm]{Lemma}

\newtheorem{conj}[thm]{Conjecture}
\numberwithin{equation}{section}
\newcommand{\C}{\mathbb C}
\newcommand{\Z}{\mathbb Z}
\DeclareMathOperator{\Ind}{Ind}
\DeclareMathOperator{\sgn}{sgn}
\DeclareMathOperator{\Hom}{Hom}
\newcolumntype{Y}{@{}w{c}{1.32em}@{}}
\newcommand{\fivefourtableau}[2]{%
  \begin{array}{|*{5}{Y|}}\hline
  #1\\ \hline
  #2\\ \cline{1-4}
  \end{array}%
}

\title[The Saxl Conjecture]{The Saxl Conjecture}
\author[Zachary Slonim]{Zachary Slonim$^\star$}
\date{\today}
\thanks{\thinspace $^\star$Department of Mathematics, UCLA, Los Angeles, CA 90095, USA.
 Email: \texttt{zachslonim@math.ucla.edu}}
\begin{document}

\begin{abstract}
Recently, OpenAI \cite{OAI26} proved the Saxl conjecture, which asserts that for $\rho_m:=(m,m-1,\ldots,1)$ and any $\lambda\vdash\binom{m+1}{2}$, the Kronecker coefficient $g(\rho_m,\rho_m,\lambda)$ is positive. We give an exposition of the proof to make the result more accessible. The main difference is that we put everything into the standard representation-theoretic language of tabloids. We construct a cyclic submodule of $S^{\rho_m}\otimes S^{\rho_m}$ and induct on $m$ to show that it contains every $S^\lambda$.
\end{abstract}

\maketitle

\section{Introduction}

\subsection{Historical background}

The Saxl conjecture arose from a question about nonabelian finite simple groups. Given such a group, can one find an irreducible character whose square contains every irreducible character? For groups of Lie type, Heide, Saxl, Tiep, and Zalesski \cite[Thm~1.2]{HSTZ13} showed that the Steinberg character has this property outside an explicit family of unitary groups. They also asked the question for the alternating groups \cite[Rem.~1.3(3)]{HSTZ13}. We return to it in Section~\ref{s:alternating}.

On March 20, 2012, at the UCLA Combinatorics Seminar, Jan Saxl proposed a particular character for the symmetric group $S_{N_m}$ of triangular degree $N_m:=\binom{m+1}{2}$, namely the one indexed by the staircase partition $\rho_m:=(m,m-1,\ldots,1)$. Pak, Panova, and Vallejo record this and the more general \emph{tensor square conjecture} for symmetric groups \cite[Conjectures~1.1 and 1.2]{PPV16}.

In that paper, Pak, Panova, and Vallejo give a general criterion for constituents of tensor squares in terms of character values. Write $\chi^\lambda$ for the irreducible character indexed by $\lambda$. For a self-conjugate $\mu\vdash n$ with $n\ge1$, let $d:=\max\{i:\mu_i\ge i\}$ be its Durfee size and let $\widehat\mu:=(2\mu_i-2i+1)_{i=1}^d$ be the partition of principal hook lengths. They showed that for $\lambda\vdash n$, the condition $\chi^\lambda(\widehat\mu)\neq0$ implies $g(\mu,\mu,\lambda)>0$ \cite[Lem.~1.3]{PPV16}.

For sufficiently large staircases, Pak, Panova, and Vallejo proved that all hooks and all two-row partitions occur, along with several related families \cite[Thm~1.4]{PPV16}. Pak and Panova strengthened the character test to give the lower bound $g(\mu,\mu,\lambda)\ge|\chi^\lambda(\widehat\mu)|$ \cite[Thm~1.1]{PP17}. We refer to Section~\ref{s:bounds} for a discussion of the lower bound obtained from the proof below.

Even before the conjecture was posed, Bessenrodt and Behns had shown that the Specht module of any self-conjugate partition is an irreducible constituent of its own tensor square, with multiplicity congruent to $1$ modulo $4$ \cite[Cor.~3.2]{BB04}.

Using spin characters, Bessenrodt proved the conjecture for double hooks, i.e., partitions of Durfee size two \cite[Thm~4.10]{Bes18}. Subsequently, Li proved the conjecture for triple hooks \cite[Thm~4.22]{Li21}. For each fixed Durfee size, Li also reduced positivity for all staircases to a finite calculation \cite[Prop.~4.12]{Li21}. 

In 2015, Ikenmeyer proved that if $\lambda$ and $\rho_m$ are comparable in the dominance order, then $S^\lambda$ occurs in $S^{\rho_m}\otimes S^{\rho_m}$ \cite[Thm~2.1]{Ike15}. Note that Lemma~\ref{l:tabembed} strengthens the case $\rho_m\unrhd\lambda$ by locating these constituents in the cyclic submodule $W_m$. Ikenmeyer used a highest-weight vector approach with a triangular arrangement of two alternating tensor layers, an adaptation of which gives the definitions of $p_m$ and $q_m$ in \eqref{eq:pmqmdef}.

Luo and Sellke used existing tools to show that the tensor square contains a set of partitions of probability tending to one under each of the uniform and Plancherel measures \cite[Thms~1.5 and 1.6]{LS17}. They also proved that, for sufficiently large $m$, the fourth tensor power contains every irreducible \cite[Thm~1.4]{LS17}. Harman and Ryba subsequently used Frobenius characteristics to strengthen this to the tensor cube for every staircase \cite[Thm~1.1]{HR23}. 

Bessenrodt, Bowman, and Sutton used modular representation theory in characteristic two to prove positivity for families including all characters of $2$-height zero \cite[Thm~B]{BBS21}. Bessenrodt and Bowman further asked which constituents lie in the symmetric or exterior square \cite[Conjecture~10.2]{BB23}. This question is still open.

We may also ask the same question for other shapes and for other groups. Pak, Panova, and Vallejo proposed the tailor-made caret and the chopped square as two other candidates \cite[Conjectures~3.1 and 3.2]{PPV16}. Li obtained further positivity results for both shapes \cite[\S4.3]{Li21}, and Zhao investigated the exceptions that arise for the square partition \cite[Thms~1.5 and 1.6, Conjecture~1.7]{Zha24}. 

Letellier and Nam proved that, for $n=N_m$, the tensor square of the unipotent character of $\mathrm{GL}_n(q)$ indexed by $\rho_m$ contains every unipotent irreducible character of $\mathrm{GL}_n(q)$ \cite[Thm~1.1]{LN25}. Chen, Gu, and Osborne formulated generalizations for finite Coxeter groups and verified the exceptional types \cite[Conjectures~4.3 and 7.5, Prop.~4.8, and \S7.3]{CGO24}.

Finally, we mention OpenAI's companion paper \cite{OAI26b}, which resolves the tensor square question for symmetric groups in every degree, with exceptions at $n=2,4,9$. We make no effort to provide an exposition of the more general proof since the ideas are, in large part, similar.

\subsection{Main results}
For a positive integer $m$, let $N_m:=\binom{m+1}{2}$ and let $\rho_m:=(m,m-1,\ldots,1)\vdash N_m$ be the staircase partition with $m$ rows. For $\lambda\vdash n$, write $S^\lambda$ for the irreducible complex representation of $S_n$ indexed by $\lambda$. For $\lambda,\mu\vdash n$, the \defn{Kronecker coefficients} $g(\lambda,\mu,\nu)$ are the multiplicities in the decomposition
\begin{equation}\label{eq:krondef}
S^\lambda\otimes S^\mu\ \cong\ \bigoplus_{\nu\vdash n}(S^\nu)^{\oplus g(\lambda,\mu,\nu)}.
\end{equation}

\begin{thm}[{\normalfont\defn{The Saxl conjecture}} {\cite{OAI26}}]\label{t:saxl}
Let $m\ge1$ and $\lambda\vdash N_m$. Then, $g(\rho_m,\rho_m,\lambda)>0$. Equivalently, $S^{\rho_m}\otimes S^{\rho_m}$ contains a copy of $S^\lambda$ as an irreducible constituent.
\end{thm}

In fact, the proof gives a cyclic submodule $W_m\subseteq S^{\rho_m}\otimes S^{\rho_m}$ (see \eqref{eq:wmdef} below) generated by a single specified tensor of polytabloids. This submodule already contains a copy of every $S^\lambda$.

\begin{lem}[\textnormal{Main Lemma} {\cite{OAI26}}]\label{t:cyclic}
For $m\ge1$ and $\lambda\vdash N_m$, $W_m$ contains a copy of $S^\lambda$.
\end{lem}

\section{Standard notation}\label{s:notation}

\subsection{Partitions and dominance}
Let $[n]:=\{1,\ldots,n\}$, with $[0]:=\varnothing$. A \defn{partition} of $n$ is a weakly decreasing sequence $\lambda=(\lambda_1,\ldots,\lambda_\ell)$ of positive integers with sum $n$. We write $|\lambda|:=n$ for its \defn{size}, $\ell(\lambda):=\ell$ for its \defn{length}, and $\lambda\vdash n$ to indicate that $\lambda$ is a partition of $n$. The empty partition has size and length zero. We set $\lambda_i:=0$ for $i>\ell(\lambda)$. The \defn{diagram} of $\lambda$ and the parts of its \defn{conjugate} $\lambda'$ are given by
\[\mathrm{sh}(\lambda):=\{(i,j)\in\Z_{\ge1}^2:j\le\lambda_i\},\qquad \lambda'_j:=\#\{i:\lambda_i\ge j\}.\]
We number the rows from top to bottom and the columns from left to right. We write $\eta\subseteq\lambda$ if $\mathrm{sh}(\eta)\subseteq\mathrm{sh}(\lambda)$. For two partitions $\lambda,\mu$ of the same size, we define the \defn{dominance order} by
\[\begin{aligned}\lambda\unrhd\mu\quad\Longleftrightarrow\quad \sum_{i=1}^j\lambda_i\ge\sum_{i=1}^j\mu_i,\qquad \text{for each }j\ge1.\end{aligned}\]

\subsection{Tableaux, tabloids, and Specht modules}
We follow Sagan's conventions \cite[\S\S2.1--2.5]{Sag01}. A \defn{tableau} of shape $\lambda\vdash n$ is a bijective filling $t:\mathrm{sh}(\lambda)\to[n]$. The symmetric group $S_n$ acts on tableaux by permuting their entries, so $(gt)(i,j):=g(t(i,j))$. The \defn{transpose} $t'$ has shape $\lambda'$ and is given by $t'(j,i):=t(i,j)$.

Two tableaux are \defn{row equivalent} if the sets of entries in corresponding rows agree. The \defn{tabloid} $\{t\}$ is the row equivalence class of $t$. The action on tabloids is given by $g\{t\}:=\{gt\}$. The \defn{permutation module} $M^\lambda$ is the complex representation of $S_n$ with basis the distinct tabloids $\{t\}$ of shape $\lambda$. We give $M^\lambda$ the $S_n$-invariant Hermitian inner product for which the tabloid basis is orthonormal \cite[\S2.4, eq.~(2.3)]{Sag01}. Namely, we set
\[\langle\{t_1\},\{t_2\}\rangle:=\begin{cases}1 & \text{if }\{t_1\}=\{t_2\},\\ 0 & \text{otherwise},\end{cases}\]
and extend linearly in the first argument and conjugate-linearly in the second.

For a tableau $t$, its \defn{column stabilizer} $C_t\subseteq S_n$ consists of the permutations that preserve each column of $t$ setwise. The \defn{polytabloid} of $t$ and the \defn{Specht module} of shape $\lambda$ are
\begin{equation}\label{eq:polydef}
e_t:=\sum_{h\in C_t}\sgn(h)\,h\{t\},\qquad S^\lambda:=\operatorname{span}_{\C}\{e_t:t\text{ is a tableau of shape }\lambda\}\subseteq M^\lambda.
\end{equation}
\begin{lem}[{\cite[Prop.~2.3.5]{Sag01}}]\label{l:cyclicspecht}
 For every tableau $t$ of shape $\lambda\vdash n$, we have $S^\lambda=\C[S_n]e_t$.
\end{lem}
By Sagan's sign lemma \cite[Lem.~2.4.1(1)]{Sag01}, each column permutation acts on the polytabloid by its sign. Thus,
\begin{equation}\label{eq:colsign}
h e_t=\sgn(h)e_t,\qquad \text{for each }h\in C_t.
\end{equation}

\subsection{Tensor products, induction, and multiplicities}
All representations are over $\C$. We use $\otimes$ for both tensor products. If $V$ and $U$ are representations of the same group $G$ and we regard $V\otimes U$ as a $G$-module, the action is diagonal, $g(v\otimes u):=gv\otimes gu$, as in \eqref{eq:krondef}. For a $G$-module $V$ and an $H$-module $U$, we regard $V\otimes U$ as a $G\times H$-module by $(g,h)(v\otimes u):=gv\otimes hu$. This is the \defn{outer tensor product} \cite[\S1.11]{Sag01}. For a subgroup $H\subseteq G$ and an $H$-module $V$, we write $\Ind_H^G(V):=\C[G]\otimes_{\C[H]}V$ for the \defn{induced module}. The symbol $\varepsilon$ denotes the sign representation of the symmetric group under consideration.

For $\eta\vdash a$ and $\nu\vdash b$, define the \defn{Littlewood--Richardson coefficients} $c_{\eta,\nu}^\lambda$ by the decomposition
\begin{equation}\label{eq:lrdef}
\Ind_{S_a\times S_b}^{S_{a+b}}(S^\eta\otimes S^\nu)\ \cong\ \bigoplus_{\lambda\vdash a+b}(S^\lambda)^{\oplus c_{\eta,\nu}^\lambda}.
\end{equation}

Under the characteristic map, $c_{\eta,\nu}^\lambda$ is the coefficient of $s_\lambda$ in the product $s_\eta s_\nu$ of Schur functions. In particular, $c_{\eta,\nu}^\lambda=c_{\nu,\eta}^\lambda$ \cite[Thm~4.7.4 and \S4.9]{Sag01}. For $\alpha,\beta\vdash n$, the \defn{Kostka number} $K_{\alpha,\beta}$ counts the fillings of $\mathrm{sh}(\alpha)$ with $\beta_i$ copies of $i$ that are weakly increasing along rows and strictly increasing down columns. Young's rule identifies it with the multiplicity of $S^\alpha$ in $M^\beta$ \cite[Thm~2.11.2]{Sag01}.

\section{The staircase partition}\label{s:staircase}

In this section, we fix some definitions regarding the staircase partition that we will use throughout.

\subsection{The tableaux \texorpdfstring{$p_m$ and $q_m$}{p and q}}
Recall that $\rho_m=(m,m-1,\ldots,1)$ and $N_m=\binom{m+1}{2}$. Set $N_0:=0$. For $m\ge1$, let
\[\Delta_m:=\mathrm{sh}(\rho_m)=\{(i,j)\in\Z_{\ge1}^2:i+j\le m+1\},\qquad G_m:=S_{N_m}.\]
Fill the rows of $p_m$ (resp. $q_m$) from bottom to top with $1,\ldots,N_m$, increasing from left to right (resp. from right to left) within each row. Namely,
\begin{equation}\label{eq:pmqmdef}
p_m(i,j):=N_{m-i}+j,\qquad q_m(i,j):=N_{m-i}+m+2-i-j,\qquad \text{for each }(i,j)\in\Delta_m.
\end{equation}
For example, Figure~\ref{fig:m=5} shows the tableaux $p_5$, $q_5$, and $p_5'$.
\begin{figure}[htbp]
\[\renewcommand{\arraystretch}{1.08}
p_5=\begin{array}{|*{5}{Y|}}\hline
11&12&13&14&15\\ \hline
7&8&9&10\\ \cline{1-4}
4&5&6\\ \cline{1-3}
2&3\\ \cline{1-2}
1\\ \cline{1-1}
\end{array},\qquad
q_5=\begin{array}{|*{5}{Y|}}\hline
15&14&13&12&11\\ \hline
10&9&8&7\\ \cline{1-4}
6&5&4\\ \cline{1-3}
3&2\\ \cline{1-2}
1\\ \cline{1-1}
\end{array},\qquad
p_5'=\begin{array}{|*{5}{Y|}}\hline
11&7&4&2&1\\ \hline
12&8&5&3\\ \cline{1-4}
13&9&6\\ \cline{1-3}
14&10\\ \cline{1-2}
15\\ \cline{1-1}
\end{array}.\]
\caption{The three fixed tableaux $p_m,q_m$, and $p_m'$ for $m=5$.}
\label{fig:m=5}
\end{figure}

The tableaux $p_m$ and $q_m$ have the same tabloid, so $\{p_m\}=\{q_m\}$. For $x\in[N_m]$, let $r(x)$ be the row in which $x$ is placed in $p_m$ and $q_m$. Let $c_p(x)$ and $c_q(x)$ be the columns in which $x$ is placed in $p_m$ and $q_m$, respectively. In coordinates,
\[(r(x),c_p(x)):=p_m^{-1}(x),\qquad (r(x),c_q(x)):=q_m^{-1}(x).\]
Reversing row $r(x)$, which has length $m+1-r(x)$, gives
\begin{equation}\label{eq:rowcols}
r(x)+c_p(x)+c_q(x)=m+2,\qquad \text{for each }x\in[N_m].
\end{equation}
By \eqref{eq:polydef}, the two polytabloids are
\begin{equation}\label{eq:stairpoly}
e_{p_m}=\sum_{h\in C_{p_m}}\sgn(h)\,h\{p_m\},\qquad e_{q_m}=\sum_{k\in C_{q_m}}\sgn(k)\,k\{p_m\}.
\end{equation}
Each generates $S^{\rho_m}$ by Lemma~\ref{l:cyclicspecht}. The module in Main Lemma~\ref{t:cyclic} is generated by their tensor product under the diagonal action of $G_m$. Namely,
\begin{equation}\label{eq:wmdef}
w_m:=e_{p_m}\otimes e_{q_m},\qquad W_m:=\C[G_m]w_m\subseteq S^{\rho_m}\otimes S^{\rho_m}.
\end{equation}

\subsection{Cutting the staircase}
Let $m\ge2$ and $1\le s<m$, and define $n:=m-s$. The first $s$ rows of $\Delta_m$ form the diagram $B_{m,s}:=\mathrm{sh}(\beta_{m,s})$, where $\beta_{m,s}:=(m,m-1,\ldots,n+1)$. The entries of $p_m$ and $q_m$ in these rows form the interval
\begin{equation}\label{eq:cutgroup}
I_{m,s}:=\{N_n+1,\ldots,N_m\},\qquad H_{m,s}:=G_n\times S_{I_{m,s}}\ \subseteq G_m.
\end{equation}
Here, $S_{I_{m,s}}$ acts on the entries of $I_{m,s}$, fixing $[N_n]$ pointwise. We identify it with $S_{N_m-N_n}$ via $j\mapsto N_n+j$. Thus, $H_{m,s}$ is the setwise stabilizer of $I_{m,s}$ in $G_m$. We use this identification for the tabloids and Specht modules on the top $s$ rows.

Let $p_{m,s}:=p_m|_{B_{m,s}}$ and $q_{m,s}:=q_m|_{B_{m,s}}$ so that $S_{I_{m,s}}$ acts on them by permuting their entries. The first row of Figure~\ref{fig:pathcase} shows the case $m=5$ and $s=2$. By construction, the bottom $n$ rows of $p_m$ and $q_m$ are precisely $p_n$ and $q_n$, respectively. As in \eqref{eq:wmdef}, define
\begin{equation}\label{eq:ymdef}
y_{m,s}:=e_{p_{m,s}}\otimes e_{q_{m,s}},\qquad Y_{m,s}:=\C[S_{I_{m,s}}]y_{m,s}\subseteq S^{\beta_{m,s}}\otimes S^{\beta_{m,s}}.
\end{equation}

For a tabloid $\{t\}$ of shape $\rho_m$, let $L_s(\{t\})$ be the set of entries in the first $s$ rows of $t$. Define a projection on the basis of $M^{\rho_m}\otimes M^{\rho_m}$ by
\begin{equation}\label{eq:cutproj}
\widetilde\pi(\{t_1\}\otimes\{t_2\}):=\begin{cases}
\{t_1\}\otimes\{t_2\}, & L_s(\{t_1\})=L_s(\{t_2\}),\\
0, & \text{otherwise}.
\end{cases}
\end{equation}

We extend $\widetilde\pi$ linearly and write $\pi:=\widetilde\pi|_{W_m}:W_m\to(M^{\rho_m})^{\otimes2}$. Since $L_s(g\{t\})=gL_s(\{t\})$ for each $g\in G_m$, both $\widetilde\pi$ and $\pi$ are $G_m$-equivariant. When $L_s(\{t\})=I_{m,s}$, let $t^{\mathrm{top}}$ and $t^{\mathrm{bot}}$ denote the tableaux obtained by taking the first $s$ and the last $n$ rows of $t$, respectively. Note that the corresponding tabloids depend only on $\{t\}$. On the span of the pairs for which $L_s(\{t_1\})=L_s(\{t_2\})=I_{m,s}$, define
\begin{equation}\label{eq:splitrows}
\Theta(\{t_1\}\otimes\{t_2\}):=\left(\{t_1^{\mathrm{bot}}\}\otimes\{t_2^{\mathrm{bot}}\}\right)\otimes\left(\{t_1^{\mathrm{top}}\}\otimes\{t_2^{\mathrm{top}}\}\right).
\end{equation}
Stacking the rows of the four tabloids on the right recovers $\{t_1\}$ and $\{t_2\}$ and gives the inverse to $\Theta$. Moreover, $\Theta$ is $H_{m,s}$-equivariant since the two factors of $H_{m,s}$ permute $[N_n]$ and $I_{m,s}$ independently. Thus, $\Theta$ is an isomorphism of its domain with $(M^{\rho_n})^{\otimes2} \otimes(M^{\beta_{m,s}})^{\otimes2}$. 

\section{Proof of Theorem~\ref{t:saxl}}\label{s:saxlproof}

Fix $m\ge1$ and $\lambda\vdash N_m$. We proceed by strong induction on $m$. The dominance case $\rho_m\unrhd\lambda$ includes $m=1$ and gives the base case for every $m$ by the following lemma from Section~\ref{s:tabembed}.

\begin{lem}\label{l:tabembed}
Let $m\ge1$. There is an embedding of $\C[G_m]$-modules
\[\iota:M^{\rho_m}\otimes\varepsilon\hookrightarrow W_m.\]
\end{lem}

Suppose $\rho_m\unrhd\lambda$. Conjugation reverses dominance and $\rho_m'=\rho_m$, so $\lambda'\unrhd\rho_m$. By Young's rule \cite[Thm~2.11.2]{Sag01}, $S^{\lambda'}$ occurs in $M^{\rho_m}$ with multiplicity $K_{\lambda',\rho_m}$. This multiplicity is positive by \cite[Thm~1.1]{Fay19}. Since $S^{\lambda'}\otimes \varepsilon\cong S^\lambda$ \cite[Lem.~4.1]{PPV16}, Lemma~\ref{l:tabembed} places a copy of $S^\lambda$ in $W_m$.

Now, suppose $\rho_m\ntrianglerighteq\lambda$ and assume Main Lemma~\ref{t:cyclic} for $1\le n<m$. We cut below the first or second row ($s=1$ or $2$), using the following lemma, proved in Section~\ref{s:cutquot}.

\begin{lem}\label{l:cutquot}
Let $m\ge 2$ and $1\le s<m$. Set $n:=m-s$. There is a surjection of $\C[G_m]$-modules
\[W_m\twoheadrightarrow\Ind_{H_{m,s}}^{G_m}(W_n\otimes Y_{m,s}).\]
\end{lem}

For $s=1$, both polytabloids in \eqref{eq:ymdef} equal the unique tabloid of shape $(m)$ on $I_{m,1}$, so $Y_{m,1}\cong S^{(m)}$ is trivial. For $s=2$, we prove the following lemma in Section~\ref{s:tworow}.

\begin{lem}\label{l:tworow}
Let $m\ge3$. Then, $Y_{m,2}=S^{(m,m-1)}\otimes S^{(m,m-1)}$.
\end{lem}
Taking $d=m$ in the second identity of \cite[Cor.~4.1]{BWZ10} then gives
\begin{equation}\label{eq:tworowsq}
Y_{m,2}\cong\bigoplus_{\substack{\nu\vdash 2m-1\\\ell(\nu)\le4}} S^\nu.
\end{equation}

To find a constituent in Lemma~\ref{l:cutquot}, we use the following lemma from Section~\ref{s:lrcut}.

\begin{lem}\label{l:lrcut}
Let $\lambda$ be a partition, and fix integers $q\ge1$ and $K\ge0$. If $\lambda_1+\cdots+\lambda_q\ge K$, then there exist partitions $\eta\subseteq\lambda$ and $\nu\vdash K$ such that $|\eta|=|\lambda|-K$, $\ell(\nu)\le q$, and $c_{\eta,\nu}^\lambda>0$.
\end{lem}

First, if $\lambda_1\ge m$, take $s=1$. By Lemma~\ref{l:lrcut} with $q=1$ and $K=m$, there exist $\eta\vdash N_m-m=N_{m-1}$ and $\nu\vdash m$ with $\ell(\nu)\le1$ and $c_{\eta,\nu}^\lambda>0$. Hence, $\nu=(m)$ and $Y_{m,1}\cong S^\nu$.

Second, if $\lambda_1<m$, take $s=2$. We claim that the first four rows of $\lambda$ contain at least $2m-1$ boxes. Since $\rho_m\ntrianglerighteq\lambda$, some partial sum of $\lambda$ exceeds the corresponding partial sum of $\rho_m$. Since the first $m$ parts of $\rho_m$ already sum to $N_m$, there is an index $k<m$ for which
\[\sum_{i=1}^k\lambda_i>\sum_{i=1}^k(m+1-i)=k(m-1)+\frac{k(3-k)}2.\]
Since $\lambda_1\le m-1$, the left side is at most $k(m-1)$, so $k\ge4$. In particular, $m\ge5$, so we may apply Lemma~\ref{l:tworow}. Since the parts of $\lambda$ are weakly decreasing,
\[\sum_{i=1}^4\lambda_i\ \ge\ \frac4k\sum_{i=1}^k\lambda_i\ >\ \frac4k\sum_{i=1}^k(m+1-i)\ =\ 4m-2(k-1)\ \ge\ 2m+4.\]
Applying Lemma~\ref{l:lrcut} with $q=4$ and $K=2m-1$ gives $\eta\vdash N_m-(2m-1)=N_{m-2}$ and $\nu\vdash2m-1$ with $\ell(\nu)\le4$ and $c_{\eta,\nu}^\lambda>0$. By \eqref{eq:tworowsq}, $Y_{m,2}$ contains a copy of $S^\nu$.

In either case, let $n:=m-s$. By induction, $W_n$ contains $S^\eta$. This and the copy of $S^\nu$ in $Y_{m,s}$ split off by semisimplicity \cite[Thm~1.5.3]{Sag01}. Taking their outer tensor product and inducing gives
\[\Ind_{H_{m,s}}^{G_m}(S^\eta\otimes S^\nu)\quad\text{is a direct summand of}\quad \Ind_{H_{m,s}}^{G_m}(W_n\otimes Y_{m,s}).\]
Since $c_{\eta,\nu}^\lambda>0$, the first module contains $S^\lambda$ by \eqref{eq:lrdef}. The second is a quotient of $W_m$ by Lemma~\ref{l:cutquot} and splits off by semisimplicity. Thus, $W_m$ contains $S^\lambda$, proving Main Lemma~\ref{t:cyclic} and hence Theorem~\ref{t:saxl}.\hfill$\square$

\section{Proof of Lemma~\ref{l:tabembed}}\label{s:tabembed}

\begin{proof}
Fix a nonzero $z\in\varepsilon$ and define
\begin{equation}\label{eq:amdef}
a_m:=\sum_{h\in C_{p_m}}h e_{q_m}\in S^{\rho_m}.
\end{equation}
By \eqref{eq:colsign} and \eqref{eq:amdef}, we have
\begin{equation}\label{eq:colaction}
h e_{p_m}=\sgn(h)e_{p_m},\qquad h a_m=a_m,\qquad \text{for each }h\in C_{p_m}.
\end{equation}
Since $\rho_m'=\rho_m$, the tabloid $\{p_m'\}$ has shape $\rho_m$. Its rows are the columns of $p_m$, so a permutation fixes $\{p_m'\}$ precisely when it belongs to $C_{p_m}$. For a tabloid $\{t\}$ of shape $\rho_m$, choose $g\in G_m$ with $\{t\}=g\{p_m'\}$. Define
\begin{equation}\label{eq:iotadef}
\iota(\{t\}\otimes z):=\sgn(g)\,g(e_{p_m}\otimes a_m)
\end{equation}
and extend linearly. Any other $g'\in G_m$ with $\{t\}=g'\{p_m'\}$ has the form $g'=gh$ with $h\in C_{p_m}$, and \eqref{eq:colaction} gives
\[\sgn(gh)\,gh(e_{p_m}\otimes a_m)=\sgn(g)\sgn(h)^2\,g(e_{p_m}\otimes a_m).\]
Thus, $\iota$ is well-defined. To check equivariance, let $k\in G_m$. Since $k\{t\}=kg\{p_m'\}$ and $kz=\sgn(k)z$, we have
\[\iota\bigl(k(\{t\}\otimes z)\bigr)=\sgn(k)\sgn(kg)\,kg(e_{p_m}\otimes a_m)=k\iota(\{t\}\otimes z).\]
By \eqref{eq:amdef}, \eqref{eq:colaction}, and \eqref{eq:wmdef},
\[\iota(\{p_m'\}\otimes z)=e_{p_m}\otimes a_m=\sum_{h\in C_{p_m}}\sgn(h)\,h w_m\in W_m.\]
By equivariance, the entire image is contained in $W_m$.

Now, we show that $\iota$ is injective. On $M^{\rho_m}\otimes M^{\rho_m}$, we use the product inner product, given on simple tensors by $\langle v\otimes w,v'\otimes w'\rangle:=\langle v,v'\rangle\langle w,w'\rangle$. Let $\xi_m:=\{p_m\}\otimes e_{q_m}$. We claim that
\begin{equation}\label{eq:pairing}
\langle\iota(\{t\}\otimes z),\xi_m\rangle\neq0\quad\Longleftrightarrow\quad\{t\}=\{p_m'\}.
\end{equation}

First, take $\{t\}=\{p_m'\}$. For any tableau $t$, the tabloids $h\{t\}$ with $h\in C_t$ are distinct, since a permutation preserving each row and each column of $t$ fixes every entry. In particular, \eqref{eq:stairpoly} gives $\langle e_{p_m},\{p_m\}\rangle=1$. Reversing each column of $q_m$ puts $x$ in row $m+2-c_q(x)-r(x)=c_p(x)$, which is its row in $p_m'$. Thus, $\{p_m'\}$ occurs exactly once in \eqref{eq:stairpoly} for $e_{q_m}$, giving $\langle e_{q_m},\{p_m'\}\rangle=\pm1$. Since $C_{p_m}$ fixes $\{p_m'\}$,
\[\langle a_m,\{p_m'\}\rangle=|C_{p_m}|\langle e_{q_m},\{p_m'\}\rangle\neq0,\]
so $a_m\neq0$. By \eqref{eq:colaction} and invariance of the inner product,
\[|C_{p_m}|\langle a_m,e_{q_m}\rangle=\sum_{h\in C_{p_m}}\langle a_m,h e_{q_m}\rangle=\langle a_m,a_m\rangle\neq0.\]
Thus, $\langle\iota(\{p_m'\}\otimes z),\xi_m\rangle =\langle e_{p_m},\{p_m\}\rangle\langle a_m,e_{q_m}\rangle\neq 0$.

Conversely, suppose $\{t\}=g\{p_m'\}$ has nonzero pairing in \eqref{eq:pairing}. By \eqref{eq:iotadef}, both $\langle g e_{p_m},\{p_m\}\rangle$ and $\langle g a_m,e_{q_m}\rangle$ are nonzero. The first condition gives $h\in C_{p_m}$ such that $gh\{p_m\}=\{p_m\}$, so $r(ghx)=r(x)$ for each $x\in[N_m]$.

For each $i$, let $t_i$ be the set of entries in row $i$ of $t$ and let $\ell_i:=m+1-i$ be its length. Since $h$ preserves column $i$ of $p_m$ and $g$ sends that column to $t_i$, we have
\begin{equation}\label{eq:rowindices}
\{r(x):x\in t_i\}=\{r(ghx):c_p(x)=i\}=\{r(x):c_p(x)=i\}=[\ell_i],\qquad \text{for each }1\le i\le m.
\end{equation}

We next show that the second condition implies $C_{g p_m}\cap C_{q_m}=\{1\}$. Indeed, if an element of this intersection sends $x$ to $y\neq x$, then $x$ and $y$ lie in the same column of $gp_m$ and in the same column of $q_m$. Thus, $\tau:=(x\,y)\in C_{gp_m}\cap C_{q_m}$. Since $C_{g p_m}=gC_{p_m}g^{-1}$, equation~\eqref{eq:colaction} gives $\tau g a_m=g a_m$. On the other hand, $\tau e_{q_m}=-e_{q_m}$ by \eqref{eq:colsign}. This contradicts the nonzero pairing, since invariance gives
\[\langle g a_m,e_{q_m}\rangle=\langle \tau g a_m,\tau e_{q_m}\rangle=-\langle g a_m,e_{q_m}\rangle.\]

In particular, each column of $g p_m$ meets each column of $q_m$ in at most one entry. Thus, the $\ell_i$ column indices $c_q(x)$ for $x\in t_i$ are distinct, and their sum is at least $1+\cdots+\ell_i$. Summing over $i$ gives equality, since row $i$ of $q_m$ meets exactly columns $1,\ldots,\ell_i$ and each entry is counted once. It follows that equality holds for each $i$, so
\begin{equation}\label{eq:colindices}
\{c_q(x):x\in t_i\}=[\ell_i],\qquad \text{for each }1\le i\le m.
\end{equation}
Combining \eqref{eq:rowindices} and \eqref{eq:colindices} gives
\begin{equation}\label{eq:rowsum}
\sum_{x\in t_i}\bigl(c_q(x)+r(x)\bigr)=2\sum_{j=1}^{\ell_i}j=\ell_i(m+2-i),\qquad \text{for each }1\le i\le m.
\end{equation}

We show by induction on $i$ that $t_i$ is the set of entries in column $i$ of $p_m$. Suppose this holds for rows $1,\ldots,i-1$, which is vacuous for $i=1$. These rows contain all entries in the first $i-1$ columns of $p_m$, so $c_p(x)\ge i$ for each $x\in t_i$. By \eqref{eq:rowcols}, each of the $\ell_i$ summands in \eqref{eq:rowsum} is at most $m+2-i$. Their sum is $\ell_i(m+2-i)$, so each attains equality. Hence, $c_p(x)=i$ for every $x\in t_i$. Since column $i$ has $\ell_i$ entries, this proves the inductive claim. Thus, $\{t\}=\{p_m'\}$, proving \eqref{eq:pairing}.

Finally, choose a set $\mathcal R$ of representatives for the left cosets of $C_{p_m}$ in $G_m$ and suppose
\begin{equation}\label{eq:cosetrel}
\sum_{g\in\mathcal R}d_g\,\iota(g\{p_m'\}\otimes z)=0.
\end{equation}
Fix $h\in\mathcal R$. By equivariance of $\iota$ and invariance of the inner product,
\[\langle\iota(g\{p_m'\}\otimes z),h\xi_m\rangle=\sgn(h)\,\langle\iota(\{h^{-1}g p_m'\}\otimes z),\xi_m\rangle.\]
By \eqref{eq:pairing}, the right side is nonzero exactly when $h^{-1}g\in C_{p_m}$, or equivalently $g=h$. Taking the inner product of the relation in \eqref{eq:cosetrel} with $h\xi_m$ thus gives $d_h=0$. Letting $h$ vary over $\mathcal R$ proves injectivity.
\end{proof}

\section{Proof of Lemma~\ref{l:cutquot}}\label{s:cutquot}

\begin{proof}
Fix $1\le s<m$ and let $n:=m-s$. We show that the image of $\pi$ in \eqref{eq:cutproj} is the induced module in the statement of the lemma. By \eqref{eq:stairpoly},
\[w_m=\sum_{\substack{h\in C_{p_m}\\k\in C_{q_m}}}\sgn(hk)\,h\{p_m\}\otimes k\{p_m\}.\]
Since $L_s(\{p_m\})=I_{m,s}$, the term indexed by $(h,k)$ survives the projection precisely when $h I_{m,s}=k I_{m,s}$. We claim that in this case,
\begin{equation}\label{eq:cutset}
h I_{m,s}=k I_{m,s}=I_{m,s}.
\end{equation}
Indeed, let $J:=h I_{m,s}=k I_{m,s}$. The permutation $h$ preserves $c_p$ and $k$ preserves $c_q$, so
\[\sum_{x\in J}c_p(x)=\sum_{x\in I_{m,s}}c_p(x),\qquad \sum_{x\in J}c_q(x)=\sum_{x\in I_{m,s}}c_q(x).\]
Since $|J|=|I_{m,s}|$, equation~\eqref{eq:rowcols} then implies that
\[\sum_{x\in J}r(x)=\sum_{x\in I_{m,s}}r(x).\]
But $I_{m,s}$ consists of all entries $x$ with $r(x)\le s$. So, if $J\neq I_{m,s}$, the left side is strictly larger than the right. This proves \eqref{eq:cutset}.

It follows that the terms of $\pi(w_m)$ are indexed by
\[h\in C_{p_m}\cap H_{m,s}=C_{p_n}\times C_{p_{m,s}},\qquad k\in C_{q_m}\cap H_{m,s}=C_{q_n}\times C_{q_{m,s}}.\]
Indeed, an element of either intersection permutes the entries in the top part and the bottom part of each column independently. Thus, $h=h_1h_2$ and $k=k_1k_2$, where $h_1,k_1$ act on $[N_n]$ and $h_2,k_2$ on $I_{m,s}$. By \eqref{eq:splitrows}, we have
\[\Theta(h\{p_m\}\otimes k\{p_m\}) = (h_1\{p_n\}\otimes k_1\{q_n\})\otimes(h_2\{p_{m,s}\}\otimes k_2\{q_{m,s}\}).\]
Its coefficient in $\Theta(\pi(w_m))$ is $\sgn(hk)=\sgn(h_1)\sgn(k_1)\sgn(h_2)\sgn(k_2)$. Summing independently over the four column stabilizers and applying \eqref{eq:polydef} gives
\begin{equation}\label{eq:cutgen}
\Theta(\pi(w_m))=(e_{p_n}\otimes e_{q_n})\otimes(e_{p_{m,s}}\otimes e_{q_{m,s}})=w_n\otimes y_{m,s}.
\end{equation}

Let $V_0:=\C[H_{m,s}]\pi(w_m)$. By $H_{m,s}$-equivariance of $\Theta$, equation~\eqref{eq:cutgen} identifies $V_0$ with $W_n\otimes Y_{m,s}$, since the two factors of $H_{m,s}$ translate $w_n$ and $y_{m,s}$ independently.

For each left coset $gH_{m,s}$, every basis pair occurring in $gV_0$ has $g I_{m,s}$ as its common set of entries in the first $s$ rows. Since $H_{m,s}$ is the stabilizer of $I_{m,s}$, distinct cosets give disjoint supports in the tabloid basis. Since $W_m=\C[G_m]w_m$ and $\pi$ is equivariant, the translates of $V_0$ span $\pi(W_m)$. The coset description of induction \cite[Def.~1.12.2]{Sag01} therefore gives
\[\pi(W_m)=\bigoplus_{gH_{m,s}\in G_m/H_{m,s}}gV_0\cong\Ind_{H_{m,s}}^{G_m}(V_0)\cong\Ind_{H_{m,s}}^{G_m}(W_n\otimes Y_{m,s}),\]
completing the proof.
\end{proof}

\section{Proof of Lemma~\ref{l:tworow}}\label{s:tworow}

\begin{proof}
Let $s:=2$, so $\beta_{m,2}=(m,m-1)$. By \eqref{eq:ymdef}, $Y_{m,2}\subseteq S^{(m,m-1)}\otimes S^{(m,m-1)}$. The latter is spanned by the tensors $e_p\otimes e_q$, where $p,q$ are tableaux of shape $(m,m-1)$ with entries in $I_{m,2}$. It suffices to show that each such tensor belongs to $Y_{m,2}$.

Each of $p$ and $q$ has $m-1$ two-box columns and one singleton column. We write $(x,y)$ for a column with top entry $x$ and bottom entry $y$. We then visualize the pair $(p,q)$ as a directed multigraph $G_{p,q}$ with vertex set $I_{m,2}$ as follows. Draw a red edge from $x$ to $y$ for each column $(x,y)$ of $p$, and do the same for $q$ with blue edges.

Let $u_p:=p(1,m)$ and $u_q:=q(1,m)$ be the singleton entries. Each vertex has one edge of each color, except that $u_p$ has no red edge and $u_q$ has no blue edge. Hence, ignoring directions, the graph consists of a path (possibly of length $0$) from $u_p$ to $u_q$ and a possibly empty collection of cycles. The colors alternate along every component. Two parallel edges of different colors form a cycle of length two.

Note that $G_{p_{m,2},q_{m,2}}$ is a single path. In particular, let
\[x_i:=q_{m,2}(1,i), \quad \text{for each }1\le i\le m,\qquad y_i:=q_{m,2}(2,i), \quad \text{for each }1\le i<m.\]
The blue edges join $x_i$ to $y_i$. Reversing each row gives $p_{m,2}$, so the red edges join $x_{i+1}$ to $y_i$. Thus, the path is
\[(x_1,y_1,x_2,y_2,\ldots,x_{m-1},y_{m-1},x_m).\]

We induct on the number of cycles. In the base case, $G_{p,q}$ is a single path $(z_1,\ldots,z_{2m-1})$, with $z_1=u_p$ and $z_{2m-1}=u_q$. Both paths start with a blue edge. Define $g\in S_{I_{m,2}}$ by
\[g(x_i):=z_{2i-1}, \quad \text{for each }1\le i\le m,\qquad g(y_i):=z_{2i}, \quad \text{for each }1\le i<m.\]

The permutation $g\in S_{I_{m,2}}$ carries the columns of $p_{m,2}$ to those of $p$ and the columns of $q_{m,2}$ to those of $q$, up to rearranging the columns and reversing some two-box columns. Since $C_{gt}=gC_tg^{-1}$, we have $e_{gt}=ge_t$ by \eqref{eq:polydef}. Reordering whole columns of equal height preserves both the tabloid and the column stabilizer, and reversing a two-box column multiplies the polytabloid by $-1$ by \eqref{eq:colsign}. Thus,
\[e_p\otimes e_q=\pm (ge_{p_{m,2}}\otimes ge_{q_{m,2}})=\pm g y_{m,2}\in Y_{m,2}.\]

\pagebreak[3]
For example, let $m=5$ and take the tableaux $p,q$ in the second row of Figure~\ref{fig:pathcase}. In cycle notation, take
\[g:=(7\,\,14\,\,9\,\,10\,\,8\,\,12\,\,13\,\,11\,\,15).\]
Then, we obtain $p$ from $gp_{5,2}$ by reversing the order of the four two-box columns and then flipping the second column. We obtain $q$ from $gq_{5,2}$ by flipping the first and fourth columns. Thus, $e_p\otimes e_q=(-1)^3 g y_{5,2}=-g y_{5,2}$.

\begin{figure}[htbp]
\centering
\newcommand{\drawexamplepath}[3]{%
  \begin{tikzpicture}[x=0.96cm,baseline=-0.5ex]
    \foreach \entry [count=\i from 0] in {#1}
      \node[graph vertex] (v\i) at (\i,0) {\entry};
    \foreach \i/\j in {#2} \draw[blue column] (v\i)--(v\j);
    \foreach \i/\j in {#3} \draw[red column] (v\i)--(v\j);
  \end{tikzpicture}%
}
{\small
\begin{tabular}{@{}r@{\quad}r@{\qquad}c@{}}
$p_{5,2}=\fivefourtableau{11&12&13&14&15}{7&8&9&10}$ &
$q_{5,2}=\fivefourtableau{15&14&13&12&11}{10&9&8&7}$ &
\drawexamplepath{15,10,14,9,13,8,12,7,11}{0/1,2/3,4/5,6/7}{2/1,4/3,6/5,8/7}\\[1.2em]
$p:=\fivefourtableau{9&10&13&15&7}{8&11&12&14}$ &
$q:=\fivefourtableau{8&9&11&14&15}{7&10&12&13}$ &
\drawexamplepath{7,8,9,10,11,12,13,14,15}{1/0,2/3,4/5,7/6}{2/1,3/4,6/5,8/7}
\end{tabular}}
\caption{An example of the base case for $m=5$.}
\label{fig:pathcase}
\end{figure}

For the inductive step, choose a red edge directed from $x$ to $y$ on a cycle of $G_{p,q}$ and let $u:=u_p$. Define $p_1$ by replacing the column $(x,y)$ of $p$ with $(u,y)$ and putting $x$ in the singleton column. Similarly, define $p_2$ by replacing $(x,y)$ with $(u,x)$ and putting $y$ in the singleton column. 

Then, $e_p=e_{p_1}-e_{p_2}$. Both $G_{p_1,q}$ and $G_{p_2,q}$ have one fewer cycle than $G_{p,q}$, so the inductive hypothesis gives $e_{p_1}\otimes e_q,e_{p_2}\otimes e_q\in Y_{m,2}$. Thus, $e_p\otimes e_q=e_{p_1}\otimes e_q-e_{p_2}\otimes e_q\in Y_{m,2}$, as desired.

Figure~\ref{fig:cyclecut} gives an example with $m=5$. Here, $u=8$, and we take the red edge from $x=7$ to $y=14$ on the cycle containing $7,14,10,$ and $12$.\qedhere

\begin{figure}[htbp]
\centering
{\small
$p:=\fivefourtableau{7&10&11&13&8}{14&12&15&9}\,,\quad
 q:=\fivefourtableau{8&12&14&15&9}{13&7&10&11}\,,\qquad
 p_1:=\fivefourtableau{8&10&11&13&7}{14&12&15&9}\,,\quad
 p_2:=\fivefourtableau{8&10&11&13&14}{7&12&15&9}$}\,.
\par\medskip\medskip\medskip
\begin{tikzpicture}[x=1cm,y=1cm]
  \foreach \offset/\redtail/\redhead/\firsttableau in
    {0/7/14/p,5.0/8/14/{p_1},10.0/8/7/{p_2}} {
    \begin{scope}[xshift=\offset cm]
      \foreach \entry/\vx/\vy in {7/0/1.15,14/1.43/1.15,10/1.43/2.27,12/0/2.27,
                                  11/2.94/2.27,15/2.94/1.15,8/0.25/0,13/1.60/0,9/2.94/0}
        \node[graph vertex] (v\entry) at (\vx,\vy) {\entry};
      \foreach \a/\b in {10/12,13/9} \draw[red column] (v\a)--(v\b);
      \foreach \a/\b in {14/10,12/7,8/13} \draw[blue column] (v\a)--(v\b);
      \draw[red column] (v11) to[bend left=38] (v15);
      \draw[blue column] (v15) to[bend left=38] (v11);
      \draw[red column] (v\redtail)--(v\redhead);
      \node at (1.47,-0.68) {$G_{\firsttableau,q}$};
    \end{scope}
  }
  \node[font=\Large] at (4.03,1.14) {$=$};
  \node[font=\Large] at (9.03,1.14) {$-$};
\end{tikzpicture}
\caption{An example of the inductive step for $m=5$.}
\label{fig:cyclecut}
\end{figure}
\end{proof}

\section{Proof of Lemma~\ref{l:lrcut}}\label{s:lrcut}

\begin{proof}
    Starting with the top row of $\lambda$, select boxes from left to right along each row until we have selected $K$ boxes in total. Let $\nu_i:=\#\{\text{selected boxes in row }i\}$ and $\nu:=(\nu_1,\nu_2,\ldots)$. The chosen boxes fill whole rows followed by at most one partial row. Thus, $\nu$ is a partition of $K$ contained in $\lambda$. Since $\lambda_1+\cdots+\lambda_q\ge K$, all the chosen boxes lie in the first $q$ rows, giving $\ell(\nu)\le q$.

    It remains to find $\eta$. By the skew Schur expansion \cite[Thm~4.9.2]{Sag01}, we have
    \[s_{\lambda/\nu}=\sum_{\eta\vdash|\lambda|-K}c_{\nu,\eta}^\lambda s_\eta.\]
    The left side is nonzero since placing $i$ in every box of row $i$ gives a semistandard filling of $\lambda/\nu$ (and $s_{\varnothing}=1$ for the empty diagram). Thus, $c_{\nu,\eta}^\lambda>0$ for some $\eta\vdash|\lambda|-K$. By symmetry in the two lower indices, $c_{\eta,\nu}^\lambda=c_{\nu,\eta}^\lambda>0$. Finally, the Littlewood--Richardson rule \cite[Thm~4.9.4]{Sag01} implies $\eta\subseteq\lambda$ since $c_{\eta,\nu}^\lambda$ counts Littlewood--Richardson tableaux of shape $\lambda/\eta$ and content $\nu$.
\end{proof}

\newpage
\section{Final remarks and open problems}\label{s:remarks}

\subsection{Quantitative bounds}\label{s:bounds}
Write $c(V,S^\lambda):=\dim\Hom_{G_m}(S^\lambda,V)$ for the multiplicity of $S^\lambda$ in a $G_m$-module $V$. Following the proof of Main Lemma~\ref{t:cyclic}, we can inductively define, for each $\lambda\vdash N_m$, a positive integer $B_m(\lambda)$ in terms of certain Kostka and Littlewood-Richardson numbers, such that
\begin{equation}\label{eq:multbound}
g(\rho_m,\rho_m,\lambda)\ge c(W_m,S^\lambda) \ge B_m(\lambda)>0.
\end{equation}

While this minimum is not usually attained, we note that for $\lambda=(2,1^{N_m-2})$, we have
\[B_m(\lambda)=c(W_m,S^\lambda)=g(\rho_m,\rho_m,\lambda)=m-1.\]

For which other partitions $\lambda\vdash N_m$ does $B_m(\lambda)$ give the exact Kronecker coefficient? In the special case of $\lambda=\rho_m$, one can show that asymptotically, we have the lower bound
\[\log(B_m(\rho_m))=\Theta(N_m).\]
By comparison, the refinement of \cite[Conjecture~6.2]{PP23} in \cite[Thm~1.3 and Prop.~5.6]{Slo26} gives
\[g(\rho_m,\rho_m,\rho_m)\sim e^{-1/24}\frac{(\dim S^{\rho_m})^3}{N_m!},\qquad \log (g(\rho_m,\rho_m,\rho_m))=\dfrac12 N_m\log N_m+O(N_m).\]

\subsection{The alternating group}\label{s:alternating}
Heide, Saxl, Tiep, and Zalesski \cite[Rem.~1.3(3)]{HSTZ13} asked whether, for each $n\ge5$, there is an irreducible character of $A_n$ whose square contains every irreducible character of $A_n$. What does the staircase construction give after restriction? We refer to \cite[\S2.5]{JK81} for a background on the representation theory of the alternating group.

For $m\ge 3$, we have a splitting $\left.S^{\rho_m}\right|_{A_{N_m}}\cong U^+\oplus U^-$ \cite[Thm~2.5.7(ii)]{JK81}. Every irreducible $A_{N_m}$-module occurs in the restriction of some $S^\lambda$, by Frobenius reciprocity. It follows from Theorem~\ref{t:saxl} that the three products
\[(U^+)^{\otimes2},\qquad U^+\otimes U^-,\qquad (U^-)^{\otimes2}\]
together contain all irreducibles of $A_{N_m}$. 

By the split character formula \cite[\S9]{PPV16}, the trivial module occurs only in $U^+\otimes U^-$ when $m\equiv2\pmod4$. For all other $m$, it occurs in both squares and is absent from the mixed product. Computations for $3\le m\le10$ suggest the following.

\begin{conj}\label{c:altsaxl}
Let $m\ge3$, and let $\left.S^{\rho_m}\right|_{A_{N_m}}\cong U^+\oplus U^-$. Then, each of $(U^+)^{\otimes 2}, U^+\otimes U^-,$ and $(U^-)^{\otimes 2}$ contain every nontrivial irreducible $A_{N_m}$-module.
\end{conj}
Can a choice of polytabloids give a cyclic submodule inside the square of a single irreducible $A_n$-module that contains every irreducible of $A_n$?

\medskip

\subsection*{Acknowledgements} We thank Igor Pak,  Karthik Sellakumaran Latha, Daniel Soskin, Kathy Xing, and Sylvester Zhang for interesting discussions and helpful comments.

\medskip

\subsection*{AI disclaimer} OpenAI's original proof of the Saxl conjecture \cite{OAI26} was written entirely by AI. The proofs given in this paper are almost entirely based on that proof. In addition, ChatGPT-6.2 Astra was used extensively to aid in the understanding and translation of the OpenAI proof. ChatGPT-6.2 Astra was also used to find references, draft sections, and verify proofs throughout the writing process. However, the final text of this paper (other than the figures) was written by the author, who takes full responsibility for the correctness and quality of the exposition.

\end{document}